\documentclass[11pt]{article}
\usepackage{mathrsfs}
\usepackage{amsfonts}
\usepackage{amsmath}
\usepackage{amssymb}
\usepackage{amsthm,amscd}
\usepackage{tikz}
\usepackage{biblatex}
\usepackage{stmaryrd}
\bibliography{ref}

\newtheorem{corollary}{Corollary}[section]
\newtheorem{theorem}{Theorem}[section]
\newtheorem{lemma}{Lemma}[section]

\newtheorem{remark}{Remark}[section]

\newtheorem{claim}{Claim}[section]

\newcommand{\C}{\mathbb{C}}

\newcommand{\D}{\mathbb{D}}

\newcommand{\T}{\mathcal{T}}
\newcommand{\M}{\mathcal{M}}
\newcommand{\X}{\mathcal{X}}

\title{Chern slope of Kodaira fibrations}

\author{Yiran Lin\footnote{Qiuzhen College, Tsinghua University. Email: lin-yr21@mails.tsinghua.edu.cn}}

\begin{document}

\maketitle

\begin{abstract}
    We prove that the Chern slope of a Kodaira fibration is less than $3-\epsilon$ for some absolute constant $\epsilon>0$. This answers a question of \cite{Catanese09}\cite{Catanese17}.
\end{abstract}

\section{Introduction}

A Kodaira fibration is a holomorphic submersion $f:S\rightarrow B$ with connected fibers, from a compact complex surface $S$ ($\dim_\C S=2$) to a compact complex curve $B$ (a Riemann surface), which is not isotrivial (recall that $f$ is called isotrivial if it is a locally trivial holomorphic fiber bundle). It is well known that these conditions force the genus $g$ of the fiber to be at least $3$ and the genus of the base $g(B)\geq2$. In particular $S$ is of general type.

Kodaira fibrations were first constructed by Kodaira in 1967 \cite{Kodaira67} and independently by Atiyah \cite{Atiyah69}. The construction of these examples was partially motivated by the multiplicativity of the signature. It is well known that the topological Euler characteristic $e$ is multiplicative for fiber bundles. In 1957 Chern, Hirzebruch and Serre \cite{Chern57} showed that the same holds for the signature $\sigma$ provided that the fundamental group of the base acts trivially on the cohomology of the fiber, and asked whether this assumption is necessary. This was answered positively by the examples of Kodaira fibrations. Indeed, a Kodaira fibration necessarily has positive signature, while the signature of both the fiber and the base are zero.

The signature of a compact complex surface is intimately related to the Chern numbers which are central objects in the study of surface geography. The signature formula of Hirzebruch, Atiyah and Singer for a compact complex surface $S$ is
\[\sigma(S)=\frac{1}{3}(c_1(S)^2-2c_2(S)).\]
Hence the positivity of $\sigma(S)$ is equivalent to the Chern slope $\nu(S)=c_1(S)^2/c_2(S)$ being greater than $2$. On the other hand, the Bogomolov-Miyaoka-Yau inequality states that $c_1(S)^2/c_2(S)\leq3$, and the theorem of Yau \cite{Yau77} further shows that the equality holds if and only if $S$ is uniformized by the ball. Liu \cite{Liu96} proved that the Chern slope of a Kodaira fibration is strictly less than $3$, in particular they cannot by uniformized by the ball, a question which had been unknown for a long time. In conclusion the Chern slope of a Kodaira fibration lies in the interval $(2,3)$.

Since the examples of Kodaira, the construction of Kodaira fibrations with various Chern slopes has been an active and fruitful area of research. Starting with a Kodaira fibration, it is not difficult to realize smaller slopes by basic constructions, while the hard question seems to be the one of finding higher slopes. In particular, it is previously unknown whether the slope is bounded away from $3$: is it true that there exists $\epsilon>0$ such
that for a Kodaira fibred surface $S$ we have $\nu(S)\leq 3-\epsilon$? (See \cite{Catanese09}\cite{Catanese17}, in which the question was attributed to Le Brun.) The highest record of $\nu(S)$ was attained by Catanese-Rollenske \cite{Catanese09}, in which the authors constructed Kodaira fibrations with Chern slope up to $2+1/3=2.66...$. See Lee-L\"onne-Rollenske \cite{LLR20} for more examples and references.

Another well known problem of similar fashion asks whether the Chern slope of a simply connected complex surface of general type can be arbitrarily close to $3$. This question was answered by Roulleau-Urz\'ua \cite{RU15}, in which the authors constructed examples of simple connected complex surfaces of general type whose slopes are dense in $(2,3)$. However, in this paper we show that the situation for Kodaira fibrations is quite different.

\begin{theorem}\label{thm1}
    There is an absolute constant $\epsilon>0$ such that for every Kodaira fibration $f:S\rightarrow B$ we have $c_1(S)^2\leq(3-\epsilon)c_2(S)$.
\end{theorem}

\begin{remark}\label{rem}
    By explicit computation one can show that $c_1(S)^2/c_2(S)\leq 3-10^{-12}$.
\end{remark}

The author would like to thank Vladimir Markovic for communication.

The paper was entirely written by the author and all proofs were discovered by the author. DeepSeek (free version) was used to search for references and correct grammatical errors.

\section{Overview of the proof}

We first recall the proof of Liu \cite{Liu96} that $\nu(S)<3$ for a Kodaira fibration $f:S\rightarrow B$. We have $c_2(S)=e(S)=(2g-2)(2g(B)-2)$, while
\begin{align*}
    c_1(S)^2&=(c_1(\Omega_{S/B})+f^*c_1(\Omega_B))^2\\
    &=c_1(\Omega_{S/B})^2+2c_1(\Omega_{S/B})\cdot f^*c_1(\Omega_B)\\
    &=c_1(\Omega_{S/B})^2+2(2g-2)(2g(B)-2).
\end{align*}
We get
\[c_1(S)^2=c_1(\Omega_{S/B})^2+2c_2(S).\]
So $\nu(S)<3$ is equivalent to $c_1(\Omega_{S/B})^2<c_2(S)$. We compute $c_1(\Omega_{S/B})^2$ in the following way.

Let $\M_g$ be the moduli space of genus $g$ Riemann surfaces. Then $f$ induces a holomorphic map $h:B\rightarrow\M_g$. We have
\[c_1(\Omega_{S/B})^2=\int_Bf_*(c_1(\Omega_{S/B})^2)=\int_Bh^*(\pi_*(c_1(\Omega)^2))\]
where $\pi:\X_g\rightarrow\M_g$ is the universal curve and $\Omega=\Omega_{\X_g/\M_g}$ is the relative cotangent bundle. By a theorem of Wolpert \cite{Wolpert86}, we have $\pi_*(c_1(\Omega)^2)=\frac{1}{2\pi^2}[\omega_{WP}]$, where $\omega_{WP}$ is the Weil-Petersson K\"ahler form on $\M_g$. By Wolpert \cite{Wolpert86}, the Weil-Petersson metric has holomorphic sectional curvature strictly less than $-\frac{1}{2\pi(g-1)}$. Then one can apply the Schwarz-Yau lemma to bound $h^*\omega_{WP}$ from above, proving $\int_Bh^*\omega_{WP}<2\pi^2c_2(S)$, and thus $c_1(\Omega_{S/B})^2<c_2(S)$.

Now we want to refine the upper bound on $h^*\omega_{WP}$ and prove $\frac{1}{2\pi^2}\int_Bh^*\omega_{WP}\leq(1-\epsilon)c_2(S)$ for some uniform $\epsilon$. The first idea that comes to mind is to push the method of Wolpert \cite{Wolpert86} and try to get an improved bound on the curvature. This approach turns out not to be easy. Instead, we compare the Weil-Petersson metric with two other well-studied metrics on $\M_g$, the Kobayashi metric and the Teichm\"uller metric. These are Finsler metrics. The defining property of the Kobayashi metric is that for every holomorphic map $h:\D\rightarrow\M_g$, the pull back of the Kobayashi metric by $h$ is dominated by the hyperbolic metric on $\D$, while the Teichm\"uller metric is defined to be the dual of the $L^1$-norm on $T^*_X\M_g\cong QD(X)$. A well-known theorem of Royden says that the Kobayashi metric and the Teichm\"uller metric are equal on $\M_g$. Therefore it remains to compare the Teichm\"uller metric with the Weil-Petersson metric. By a simple Cauchy-Schwartz we get $\|\cdot\|_{WP}\leq\sqrt{2\pi(2g-2)}\|\cdot\|_T$, which gives the naive bound $\nu(S)\leq3$. It is easy to see that the equality cannot hold (the situation is quite similar to the estimate in Wolpert \cite{Wolpert86} of the curvature). Now the key point is to prove an $\epsilon$-improved estimate (Theorem \ref{thm2}), which implies the main result.

\section{Weil-Petersson v.s. Teichm\"uller}
    Let $X$ be a closed Riemann surface of genus $g\geq2$. Let $QD(X)$ be the space of holomorphic quadratic differentials on $X$. We have the $L^1$ and $L^2$ norms on $QD(X)$, defined by
    \begin{align*}
        &\|\phi\|_1=\int_X|\phi|,\\
        &\|\phi\|_2=\left(\int_X\frac{|\phi|^2}{A}\right)^{1/2}
    \end{align*}
    where $A$ is the hyperbolic area element on $X$. By Cauchy-Schwartz we have $\|\phi\|_1\leq\sqrt{2\pi(2g-2)}\|\phi\|_2$. The equality cannot hold since $\frac{|\phi|}{A}$ cannot be a constant on $X$.
    
    Let $\M_g$ be the moduli space of genus $g$ Riemann surfaces. For $X\in\M_g$ we have $T^*_X\M_g\cong QD(X)$ \footnote{Strictly speaking, $\M_g$ is an orbifold, and we should write $T_X\T_g$ instead of $T_X\M_g$, where $\T_g$ is the Teichm\"uller space.}. The Teichmu\"uller metric $\|\cdot\|_T$ and the Weil-Petersson metric $\|\cdot\|_{WP}$ are the metrics on $T_X\M_g$ dual to $\|\cdot\|_1$ and $\|\cdot\|_2$ respectively. Then we have $\|\cdot\|_{WP}<\sqrt{2\pi(2g-2)}\|\cdot\|_T$. We push this further and prove the following
    \begin{theorem}\label{thm2}
        There is an absolute constant $\epsilon>0$ such that $\|\cdot\|_{WP}\leq(1-\epsilon)\sqrt{2\pi(2g-2)}\|\cdot\|_T$ on $\M_g$, for every $g$.
    \end{theorem}
    We first prove the corresponding inequality on a fixed hyperbolic disc (of finite radius). Fix once and for all a real number $r\in(0,1)$. (For example, one can take $r=\frac{1}{2}$.) Let $R=\log\frac{1+r}{1-r}$. Then $R$ is the radius of the disc $\D_r=\{z\in\D:|z|<r\}$ in the hyperbolic metric. Let $A=\frac{4|dz|^2}{(1-|z|^2)^2}$ be the hyperbolic area element on $\D$.
    \begin{lemma}
        There is an absolute constant $\epsilon>0$ such that for any holomorphic quadratic differential $\phi$ on $\D_r$ we have
        \begin{align*}
            \int_{\D_r}\frac{|\phi|^2}{A}\int_{\D_r}A\geq(1+\epsilon)\left(\int_{\D_r}|\phi|\right)^2.
        \end{align*}
    \end{lemma}
    \begin{proof}
        We argue by contradiction. Suppose that the conclusion is false. Then there is a sequence $\phi_n$ of holomorphic quadratic differentials on $\D_r$ such that $\|\phi_n\|_1=1$, while $\|\phi_n\|_2<(1+\frac{1}{n})/\sqrt{\mathrm{Area}(\D_r)}$. Passing to a subsequence, $\phi_n$ converges to $\phi_\infty$, uniformly on $\D_s$ for every $s<r$. We have $\|\phi_\infty\|_2\leq1/\sqrt{\mathrm{Area}(\D_r)}$.
        \begin{claim}
            $\phi_n\rightarrow\phi_\infty$ in $L^1(\D_r)$.
        \end{claim}
        Note that by Cauchy-Schwartz, $\|\phi_n\|_{L^1(\D_r\backslash\D_s)}\leq\sqrt{\mathrm{Area}(\D_r\backslash\D_s)}\|\phi_n\|_2\leq C(r-s)$, where $C$ is a constant independent of $s$. The claim follows from letting $s\rightarrow r$.

        Therefore we have $\|\phi_\infty\|_1=1$. In particular the Cauchy-Schwartz inequality
        \begin{align*}
            \int_{\D_r}\frac{|\phi_\infty|^2}{A}\int_{\D_r}A\geq\left(\int_{\D_r}|\phi_\infty|\right)^2
        \end{align*}
        is an equality. But $\frac{|\phi_\infty|}{A}=4(1-|z|^2)^2|\phi_\infty(z)|$ cannot be a constant. A contradiction.
    \end{proof}

    \begin{remark}
        By a more careful estimate one can show that if $r=\frac{1}{2}$, then $\epsilon=10^{-12}$ works. From this one deduces the inequality $c_1^2/c_2\leq3-10^{-12}$ in Remark \ref{rem}.
    \end{remark}
    Now we are ready to prove Theorem \ref{thm2} (see Kahn-Markovic \cite{KM08} for a similar argument).
    \begin{proof}
        It suffices to prove that for any closed Riemann surface $X$ and any $\phi\in QD(X)$ we have
        \begin{align*}
            \int_X\frac{|\phi|^2}{A}\int_XA\geq(1+\epsilon)\left(\int_X|\phi|\right)^2.
        \end{align*}
        Notice that the inequality is invariant under taking (unramified) coverings. Replacing $X$ by a suitable covering we may assume that the injective radius of $X$ is greater than $R$ (equip $X$ with the hyperbolic metric). For every $z\in X$ denote by $D_R(z)$ the disc of radius $R$ centered at $z$. We have
        \begin{align}\label{eq1}
        \begin{split}
            \int_X|\phi(z)||dz|^2&=\frac{1}{\mathrm{Area}(D_R)}\int_X\left(\int_{D_R(z)}A(w)\right)|\phi(z)||dz|^2\\
            &=\frac{1}{\mathrm{Area}(D_R)}\int_X\left(\int_{D_R(w)}|\phi(z)||dz|^2\right)A(w).
        \end{split}
        \end{align}
        Similarly
        \begin{align*}
            \int_X\frac{|\phi|^2}{A}&=\frac{1}{\mathrm{Area}(D_R)}\int_X\left(\int_{D_R(z)}A(w)\right)\frac{|\phi|^2}{A}(z)\\
            &=\frac{1}{\mathrm{Area}(D_R)}\int_X\left(\int_{D_R(w)}\frac{|\phi|^2}{A}\right)A(w).
        \end{align*}
        Applying the previous lemma on $D_R(w)$, we get
        \begin{align*}
            \int_X\frac{|\phi|^2}{A}\geq\frac{1+\epsilon}{\mathrm{Area}(D_R)^2}\int_X\left(\int_{D_R(w)}|\phi|\right)^2A(w).
        \end{align*}
        By Cauchy-Schwartz we get
        \begin{align*}
            \int_X\frac{|\phi|^2}{A}\geq\frac{1+\epsilon}{\mathrm{Area}(D_R)^2\mathrm{Area}(X)}\left[\int_X\left(\int_{D_R(w)}|\phi|\right)A(w)\right]^2.
        \end{align*}
        Combining this with (\ref{eq1}) we get
        \begin{align*}
            \int_X\frac{|\phi|^2}{A}\geq\frac{1+\epsilon}{\mathrm{Area}(X)}\left(\int_X|\phi|\right)^2.
        \end{align*}
        This finishes the proof of Theorem \ref{thm2}.
    \end{proof}
    
\section{Teichm\"uller v.s. Kobayashi}

We follow the convention of \cite{Ahlfors06}. The (infinitesimal) Kobayashi metric $\|\cdot\|_K$ on $\M_g$ is defined as
\[\|v\|_K=\inf\left\{k\geq0\bigg|f:\D\rightarrow\M_g\text{ holomorphic, }f(0)=X,f_*\left(k\frac{\partial}{\partial z}\Big|_0\right)=v\right\}\]
where $v\in T_X\M_g$. It satisfies the property that for every holomorphic map $f:\D\rightarrow\M_g$ and every tangent vector $v\in T\D$, we have $\|f_*(v)\|_K\leq\frac{1}{2}\|v\|_{\mathrm{hyp}}$ (see page 101 of \cite{Ahlfors06}). The celebrated Royden's theorem states that

\begin{theorem}
    $\|\cdot\|_K=\|\cdot\|_T$ on $\M_g$.
\end{theorem}

Combining this with Theorem \ref{thm2} we get

\begin{corollary}
    There is an absolute constant $\epsilon>0$ such that $\|\cdot\|_{WP}\leq(1-\epsilon)\sqrt{2\pi(2g-2)}\|\cdot\|_K$ on $\M_g$, for every $g$.
\end{corollary}

From this we derive

\begin{corollary}\label{cor1}
    Let $f:X\rightarrow\M_g$ be any holomorphic map from a closed Riemann surface $X$ to $\M_g$. Then
    \[\int_Xf^*\omega_{WP}\leq(1-\epsilon)2\pi^2(2g-2)(2g(X)-2)\]
    where $g(X)$ is the genus of $X$.
\end{corollary}
    
\begin{proof}
    By the defining property of Kobayashi metric we have $\|f_*(v)\|_K\leq\frac{1}{2}\|v\|_{\mathrm{hyp}}$ for every $v\in TX$. So the previous corollary implies $\|f_*(v)\|_{WP}\leq\frac{1}{2}(1-\epsilon)\sqrt{2\pi(2g-2)}\|v\|_{\mathrm{hyp}}$. We obtain the inequality between Riemannian $2$-tensors $f^*g_{WP}\leq\frac{1}{4}(1-\epsilon)^22\pi(2g-2)g_{\mathrm{hyp}}$. We get $f^*\omega_{WP}\leq(1-\epsilon)^2\pi(2g-2)A$ (note that the associated K\"ahler form of the hyperbolic metric is twice the hyperbolic area form\footnote{$idz\wedge d\bar z=2dx\wedge dy.$}). Integrating over $X$ gives the result.
\end{proof}

\section{Proof of Theorem \ref{thm1}}

Let $\Omega$ be the relative cotangent bundle $\Omega_{\X_g/\M_g}$ on $\X_g$, where $\pi:\X_g\rightarrow\M_g$ is the universal curve. By \cite{Wolpert86}, Corollary 5.11 (see also \cite{Liu96}, Lemma 1.2), we have
\begin{lemma}
    On $\M_g$ we have $\pi_*(c_1(\Omega)^2)=\frac{1}{2\pi^2}[\omega_{WP}]$.
\end{lemma}

Now we are ready to prove Theorem \ref{thm1}. Let $f:S\rightarrow B$ be a Kodaira fibration. Then $f$ induces a map $h:B\rightarrow\M_g$. We have
\[c_1(\Omega_{S/B})^2=\int_Bf_*(c_1(\Omega_{S/B})^2)=\int_Bh^*(\pi_*(c_1(\Omega)^2))=\frac{1}{2\pi^2}\int_Bh^*\omega_{WP}.\]
Applying Corollary \ref{cor1}, we get
\[c_1(\Omega_{S/B})^2\leq(1-\epsilon)(2g-2)(2g(B)-2)=(1-\epsilon)c_2(S).\]
Combining this with $c_1(S)^2=c_1(\Omega_{S/B})^2+2c_2(S)$ finishes the proof.

\printbibliography

@article{Wolpert86,
 author = {Wolpert, Scott A.},
 title = {Chern forms and the {Riemann} tensor for the moduli space of curves},
 fjournal = {Inventiones Mathematicae},
 journal = {Invent. Math.},
 issn = {0020-9910},
 volume = {85},
 pages = {119--145},
 year = {1986}
}

@article{Liu96,
 author = {Liu, Kefeng},
 title = {Geometric height inequalities},
 fjournal = {Mathematical Research Letters},
 journal = {Math. Res. Lett.},
 issn = {1073-2780},
 volume = {3},
 number = {5},
 pages = {693--702},
 year = {1996}
}

@book{Ahlfors06,
 author = {Ahlfors, Lars V.},
 editor = {Earle, C. J. and Kra, I. and Shishikura, M. and Hubbard, J. H.},
 title = {Lectures on quasiconformal mappings. {With} additional chapters by {C}. {J}. {Earle} and {I}. {Kra}, {M}. {Shishikura} and {J}. {H}. {Hubbard}},
 edition = {2nd enlarged and revised ed.},
 fseries = {University Lecture Series},
 series = {Univ. Lect. Ser.},
 issn = {1047-3998},
 volume = {38},
 isbn = {0-8218-3644-7},
 year = {2006},
 publisher = {Providence, RI: American Mathematical Society (AMS)}
}

@article{Kodaira67,
 author = {Kodaira, Kunihiko},
 title = {A certain type of irregular algebraic surfaces},
 fjournal = {Journal d'Analyse Math{\'e}matique},
 journal = {J. Anal. Math.},
 issn = {0021-7670},
 volume = {19},
 pages = {207--215},
 year = {1967}
}

@article{Chern57,
 author = {Chern, Shiing-Shen and Hirzebruch, Friedrich and Serre, Jean-Pierre},
 title = {On the index of a fibered manifold},
 fjournal = {Proceedings of the American Mathematical Society},
 journal = {Proc. Am. Math. Soc.},
 issn = {0002-9939},
 volume = {8},
 pages = {587--596},
 year = {1957}
}

@misc{Atiyah69,
 author = {Atiyah, Michael F.},
 title = {The signature of fibre-bundles},
 year = {1969},
 howpublished = {Global {Analysis}, {Papers} in {Honor} of {K}. {Kodaira} 73-84 (1969).}
}

@article{Yau77,
 author = {Yau, Shing-Tung},
 title = {Calabi's conjecture and some new results in algebraic geometry},
 fjournal = {Proceedings of the National Academy of Sciences of the United States of America},
 journal = {Proc. Natl. Acad. Sci. USA},
 issn = {0027-8424},
 volume = {74},
 pages = {1798--1799},
 year = {1977}
}

@article{Catanese09,
 author = {Catanese, Fabrizio and Rollenske, S{\"o}nke},
 title = {Double {Kodaira} fibrations},
 fjournal = {Journal f{\"u}r die Reine und Angewandte Mathematik},
 journal = {J. Reine Angew. Math.},
 issn = {0075-4102},
 volume = {628},
 pages = {205--233},
 year = {2009}
}

@article{Catanese17,
 author = {Catanese, Fabrizio},
 title = {Kodaira fibrations and beyond: methods for moduli theory},
 fjournal = {Japanese Journal of Mathematics. 3rd Series},
 journal = {Jpn. J. Math. (3)},
 issn = {0289-2316},
 volume = {12},
 number = {2},
 pages = {91--174},
 year = {2017}
}

@article{LLR20,
 author = {Lee, Ju A. and L{\"o}nne, Michael and Rollenske, S{\"o}nke},
 title = {Double {Kodaira} fibrations with small signature},
 fjournal = {International Journal of Mathematics},
 journal = {Int. J. Math.},
 issn = {0129-167X},
 volume = {31},
 number = {7},
 pages = {42},
 note = {Id/No 2050052},
 year = {2020}
}

@article{RU15,
 author = {Roulleau, Xavier and Urz{\'u}a, Giancarlo},
 title = {Chern slopes of simply connected complex surfaces of general type are dense in [2,3]},
 fjournal = {Annals of Mathematics. Second Series},
 journal = {Ann. Math. (2)},
 issn = {0003-486X},
 volume = {182},
 number = {1},
 pages = {287--306},
 year = {2015}
}

@misc{KM08,
      title={Random ideal triangulations and the Weil-Petersson distance between finite degree covers of punctured Riemann surfaces}, 
      author={Jeremy Kahn and Vladimir Markovic},
      year={2008},
      eprint={0806.2304},
      archivePrefix={arXiv},
      url={https://arxiv.org/abs/0806.2304}, 
}

\end{document}